\documentclass[11pt,foot]{amsart}

\usepackage{amsmath,amssymb,amsfonts,mathtools}
\usepackage{microtype}

\usepackage[utf8]{inputenc} 
\usepackage[T2A,OT1]{fontenc} 
\usepackage{ifthen} 
\usepackage{calc} 

\newtheorem{theorem}{Theorem}[section]
\newtheorem{lemma}[theorem]{Lemma}

\newtheorem{corollary}[theorem]{Corollary}

\theoremstyle{definition}
\newtheorem{definition}[theorem]{Definition}
\theoremstyle{remark}

\usepackage{graphicx}
\usepackage{hyperref}

\newcommand{\var}[2][]{\mathbf{Var}_{#1}\!\left\{ #2 \right\}}
\newcommand{\expect}[2][]{\mathbf{E}_{#1}\!\left\{ #2 \right\}}
\newcommand{\probab}[1]{\mathbf{P}\!\left\{ #1 \right\}}
\newcommand{\tr}[1]{\mathrm{tr}\!\left\{ #1 \right\}}
\newcommand{\tp}[1]{{#1}^\mathsf{T}}
\newcommand{\inv}[1]{{#1}^\mathsf{-1}}

\newcommand{\pdif}[2]{\frac{\partial}{\partial #2} \, #1}

\newcommand{\pdiff}[2]{\frac{\partial^2}{\partial #2} \, #1}
\newcommand{\ddiffrac}[2]{\frac{d #1}{d #2}}
\newcommand{\ddif}[2]{\frac{d}{d #2} \, #1}

\newcommand{\vol}[1]{\lambda_n\!\left( #1 \right)}
\newcommand{\areasymb}[1][]{\sigma_{n - 1}^{#1}}
\newcommand{\area}[2][]{\sigma_{n - 1}^{#1}\!\left( #2 \right)}
\newcommand{\indsymb}[1]{\mathbf{1}_{#1}}
\newcommand{\ind}[2]{\mathbf{1}_{#1}\!\left( #2 \right)}

\title[Gauss Inequality in $\mathbb R^n$]
      {Gauss Inequality for Star-Unimodal Random Vectors: A Direct Proof and Sharpness}

\author{Dmitrii A. Bedin}
\thanks{N.~N. Krasovskii Institute of Mathematics and Mechanics UrB RAS, Ekaterinburg, Russia. E-mail: bedin@imm.uran.ru}
\address{N.~N. Krasovskii Institute of Mathematics and Mechanics UrB RAS}
\email{bedin@imm.uran.ru}


\begin{document}

\begin{abstract}
A multivariate generalization of the Gauss inequality bounding
the probability of radial deviations from the mode
for star-unimodal distributions in $\mathbb{R}^n$ is revisited.
A new, more direct proof of the inequality is given,
without recourse to Choquet theory or semidefinite programming.
The sharpness of the inequality is established by constructing
an explicit family of distributions whose tail functions
have the bound as their upper envelope,
with the bound attained at every point.
\end{abstract}

\maketitle

\section{Introduction}

The Gauss inequality \cite{Gauss,GaussEng} 
predates the much more widely known 
Chebyshev (or Bienaym\'{e}--Chebyshev) inequality \cite{Chebyshev} and is a strengthening of it 
for one-dimensional unimodal random variables.
A concise definition of one-dimensional unimodality is due to Khinchine \cite{Khinchine}:
\begin{definition}\label{def:Khinchine}
A one-dimensional random variable $X$ is called unimodal with mode $\nu$
if its distribution function $F$ is convex on the interval $(-\infty,\nu)$
and concave on $(\nu,\infty)$.
\end{definition}

It should be noted that the mode need not be unique, for example,
when a probability density exists and has a flat maximum.
In this case, any of the modes can be chosen as $\nu$ in Definition~\ref{def:Khinchine}.

Let $\tau^2 = \expect[]{(X - \nu)^2}$. 
Then $\tau^2 = \sigma^2 + (\nu - m)^2$, where
$m = \expect[]{X}$ and $\sigma^2 = \var[]{X}$.
Suppose that $0 < \sigma, \tau < \infty$.
The Gauss inequality bounds the tail probability
in terms of the second moment about the mode:
\begin{gather}
\probab{|X - \nu| \geq \varepsilon} 
\leq 
\begin{cases}
1 - \frac{\varepsilon}{\sqrt{3}\tau}, 
& 
0 \leq \varepsilon \leq \frac{2 \tau}{\sqrt{3}}, 
\\
\frac{4 \tau^2}{9 \varepsilon^2},
& 
\varepsilon \geq \frac{2 \tau}{\sqrt{3}}. 
\end{cases}
\label{eq:gauss}
\end{gather}
The Chebyshev inequality \cite{Chebyshev},
which does not require unimodality, gives the following bound
on deviations from the mean:
\begin{gather*}
\probab{|X - m| \geq \varepsilon}
\leq
\begin{cases}
1,
&
0 \leq \varepsilon \leq \sigma,
\\
\frac{\sigma^2}{\varepsilon^2},
&
\varepsilon \geq \sigma.
\end{cases}
\end{gather*}
Applying the Markov inequality to $(X-\nu)^2$
yields the corresponding bound on deviations from the mode:
\begin{gather}
\probab{|X - \nu| \geq \varepsilon}
\leq
\begin{cases}
1,
&
0 \leq \varepsilon \leq \tau,
\\
\frac{\tau^2}{\varepsilon^2},
&
\varepsilon \geq \tau.
\end{cases}
\label{eq:chebyshev-from-nu}
\end{gather}
The Gauss bound \eqref{eq:gauss} is strictly sharper
than \eqref{eq:chebyshev-from-nu}
for every $\varepsilon>0$.

A generalization of the Chebyshev inequality to two-dimensional random variables
was first introduced in \cite{Cheb2dBerge, Cheb2dBirnbaum}
and subsequently extended to arbitrary dimensions in \cite{ChebNdLal, ChebNdOlkin}.
Throughout the paper, the dimension of the space is denoted by $n$. 
The symbols $\mathbb{S}_+^n$ and $\mathbb{S}_{++}^n$
denote the sets of real symmetric positive semidefinite
and positive definite $n\times n$ matrices, respectively.
Let $X = \tp{\begin{bmatrix} X_1 & \cdots & X_n \end{bmatrix}}$
be a random vector taking values in $\mathbb{R}^n$ 
with mean~$m$ and covariance matrix $\Sigma\in\mathbb{S}_{+}^n$. 
The norm $\lVert\cdot\rVert$ is understood to be the standard Euclidean norm:
$ \lVert X\rVert=(\tp{X}X)^{1/2}. $
One of the simplest forms of the multivariate Chebyshev inequality is, 
for $\varepsilon>0$, 
\begin{gather}
\probab{\lVert X - m \rVert \geq \varepsilon} 
\leq 
\min\left\{1, \frac{\tr{\Sigma}}{\varepsilon^2} \right\}
.
\label{eq:chebyshev-n}
\end{gather}
 
For a long time, no multivariate version of the Gauss inequality was known.
This was presumably due both to the greater difficulty of formulating
the notion of unimodality for multivariate distributions
and to technical difficulties in the proof.
For example, for one-dimensional unimodal random variables,
the density of the random variable $\lvert X-\nu\rvert$,
whenever it exists, is  nonincreasing on $(0,\infty)$.
In the multivariate case, however, this monotonicity property no longer holds.
Consider, for example, a normally distributed random vector
$X\sim\mathcal{N}(0,\sigma^2I)$ in $\mathbb{R}^n$, $n\geq 2$,
where $I$ is the identity matrix.
This distribution should clearly be regarded as unimodal 
under any reasonable definition of multivariate unimodality. 
Nevertheless, the density of $\lVert X\rVert$ is not monotone
and increases in a neighborhood of zero.

Many different definitions of unimodality have been developed for multivariate random variables.
A comprehensive treatment of these notions
and the relationships between them
is given in the monograph by Dharmadhikari and Joag-Dev
\cite{Dharmadhikari}.
Among the various notions of multivariate unimodality,
{\it star-unimodality} is particularly general
and is the notion adopted in this paper.
The definition of star-unimodality according to Dharmadhikari \cite{Dharmadhikari} is given below.

The notation $U(A)$ will be used for a random vector uniformly distributed on a Borel set
$A \subset \mathbb{R}^n$ of positive and finite Lebesgue measure.
The line segment $[a,b] \subset \mathbb{R}^n$ is defined as the set of convex combinations
of two points:
$[a,b] = \left\{ x \colon \; x = \alpha a + (1-\alpha)b, \, \alpha \in [0,1] \right\}$.

\begin{definition}
A set $A \subset \mathbb{R}^n$ is called star-shaped with respect to a point~$\nu$
if $[\nu,x] \subset A$ for every $x \in A$.
\end{definition}

\begin{definition}\label{def:star}
An $\mathbb{R}^n$-valued random vector 
is called star-unimodal with respect to a mode $\nu$
if its distribution $\mathsf{P}$ belongs to the weak closure of the convex hull
of the family of all uniform distributions $\mathsf{P}_{U(A)}$
on sets $A \subset \mathbb{R}^n$ that are star-shaped with respect to $\nu$.
\end{definition}

In the same book \cite{Dharmadhikari},
a Gauss-type inequality for a two-dimensional zero-mean star-unimodal random vector
$X = \tp{\left[X_1,X_2\right]}$
was formulated for the first time. 
Suppose that the mode $\nu = 0$, $\expect{X} = 0$, and $\var{X_1} = \var{X_2} = 1$. 
Then, for $k > 0$: 
\begin{gather}
    \probab{\lvert X_1 \rvert \geq k \; \mbox{or} \; \lvert X_2 \rvert \geq k} 
    \leq 
    \frac{1 + \sqrt{1 - \rho^2}}{2 k^2}, 
    \label{eq:Dharm-2d}
\end{gather}
where $\rho$ is the correlation coefficient between the components $X_1$ and $X_2$.
In addition, the following inequality involving a quadratic form in $X$ 
appears in the proof of \eqref{eq:Dharm-2d}:
\begin{gather}
    \probab{\tp{X} A X \geq k^2} 
    \leq 
    \left( \frac{2}{2 + \alpha} \right)^{\frac{2}{\alpha}} 
    \frac{1}{k^2} \, \expect{\tp{X} A X}.
    \label{eq:Dharm-2d-quad}
\end{gather}
Here, $k > 0$, $A\in\mathbb{S}_{++}^n$ is the matrix defining
the quadratic form, and the parameter $\alpha>0$
is associated with another important notion of unimodality,
namely, $\alpha$-unimodality,
originally introduced by Olshen and Savage \cite{OlshenSavage}.

\begin{definition}\label{def:alpha}
An $\mathbb{R}^n$-valued random vector $X$ is called $\alpha$-unimodal 
(with respect to the mode $\nu = 0$), $\alpha > 0$,
if, for every bounded, nonnegative, Borel-measurable function $g$,
the quantity $t^\alpha \, \expect{g(t X)}$ is nondecreasing for $t \in (0,\infty)$.
\end{definition}

The proof of inequality \eqref{eq:Dharm-2d-quad} is based on the properties of $\alpha$-unimodal distributions.
It is stated in \cite[p.~76]{Dharmadhikari} 
that star-unimodality in $\mathbb{R}^n$ is equivalent to $\alpha$-unimodality with $\alpha=n$. 
This equivalence is also discussed in \cite{GaussViaSemidef}. 
Consequently, inequality \eqref{eq:Dharm-2d-quad} also applies to the case considered here.

Subsequently, inequality \eqref{eq:Dharm-2d-quad}
was extended to joint distributions of quadratic forms
in arbitrary dimensions \cite{Meaux} and to homogeneous functions
of random matrices \cite{Jensen}.

Further advances on the multivariate Gauss inequality were obtained by
B.~Stellato, B.~Van Parys, P.~Goulart, and D.~Kuhn.
The most comprehensive exposition is given in B. Stellato's master's thesis \cite{StellatoMaster}.
In that work, the following theorem (Theorem~3.5.1 in \cite{StellatoMaster})
is established using a Choquet representation of unimodal distributions 
and a reformulation of the problem in terms of primal and dual semidefinite programs \cite{ChemViaSemidef}:
\begin{gather}
    \probab{\tp{(X - \mu)} \inv{\Sigma} (X - \mu) > \lambda^2} 
    \leq 
    f_{\alpha, ds}\left(\frac{\lambda}{\sqrt{n}}\right),
    \label{eq:Stellato}
\end{gather}
where $X$ is an $\alpha$-unimodal random vector in $\mathbb{R}^n$, 
$\mu = \expect{X}$, $\Sigma = \var{X} \in \mathbb{S}_{++}^n$, $\lambda \geq 0$, 
and the function $f_{\alpha, ds}$ is defined as follows
(the right-hand side of Equation 3.20 in \cite{StellatoMaster}):
\begin{gather}
    f_{\alpha, ds}(k) 
    = 
    \begin{cases}
    1 - \left(\frac{\alpha}{2 + \alpha}\right)^{\frac{\alpha}{2}} k^\alpha, & 
    0 \leq k \leq \left(\frac{2 + \alpha}{\alpha}\right)^{\frac{1}{2}} \left( \frac{2}{2 + \alpha} \right)^{\frac{1}{\alpha}}, \\ 
    \left( \frac{2}{2 + \alpha} \right)^{\frac{2}{\alpha}} \frac{1}{k^2}, & 
    k > \left(\frac{2 + \alpha}{\alpha}\right)^{\frac{1}{2}} \left( \frac{2}{2 + \alpha} \right)^{\frac{1}{\alpha}}. 
    \end{cases}
    \label{eq:Stellato-falp}
\end{gather}
Unlike the bound in \eqref{eq:Dharm-2d-quad},
the function in \eqref{eq:Stellato-falp} includes 
a separate branch for small values of $k$.

Although this is not explicitly stated in Theorem 3.5.1,
all the results on which it relies are established under the assumption
that the mean $\mu$ coincides with the mode $\nu$ of the distribution,
which is a rather significant restriction.
Furthermore, in inequality \eqref{eq:Stellato},
the ellipsoid whose exterior probability is bounded
is determined by the covariance matrix $\Sigma$, 
rather than being specified independently of it.
This also limits the applicability of inequality \eqref{eq:Stellato}.

Earlier in the thesis \cite{StellatoMaster}, 
the following equality can be deduced from the relations 
obtained in the proof of Theorem 3.4.1
for a possibly degenerate ellipsoid centered at the mean $m$
and defined by a matrix $C \in \mathbb{S}_{+}^n$:
\begin{gather}
    \sup \limits_{X \sim \mathcal{P}_{\alpha}(m, \Sigma)}
    \probab{\tp{(X - m)} C (X - m) > 1}
    =
    f_{\alpha, ds}\left( (\tr{C \, \Sigma})^{-1/2} \right).
    \label{eq:Stellato-main}
\end{gather}
Here, $\mathcal{P}_{\alpha}(m, \Sigma)$ denotes the class of $\alpha$-unimodal distributions
with mean $m$, which coincides with the mode $\nu$, and covariance matrix
$\Sigma \in \mathbb{S}_{+}^n$.
If $\tr{C\Sigma}=0$, the right-hand side of
\eqref{eq:Stellato-main} is understood to be zero.
For example, an inequality for the probability outside a ball can be derived from this general inequality.
It should be noted, however, that the equality
\eqref{eq:Stellato-main} is not explicitly stated
as a separate theorem in \cite{StellatoMaster}.
The value of the supremum is obtained by solving
a dual semidefinite programming problem,
without explicitly constructing an extremal distribution.

Another treatment of the same problem was given in \cite{GaussViaSemidef}.
There, the following inequality (Lemma~4 in \cite{GaussViaSemidef}) is stated for 
an $\alpha$-unimodal random vector 
$X$ (its components are $X_i$) 
with mean $m = \expect{X}$ and covariance matrix $\var{X} = (\sigma^2 / n) I$:
\begin{gather*}
    \probab{\max \limits_{i} \lvert X_i - m_i \rvert \geq k \sigma} 
    \leq f_{\alpha, ds}(k). 
\end{gather*}
However, as in the results \eqref{eq:Stellato} and \eqref{eq:Stellato-main},
the requirement that the mode coincide with the mean is retained.

Subsequent work has considered $\alpha$-unimodal distributions without requiring
the mean to coincide with the mode. In particular, Li, Jiang, and Mathieu
\cite{LiJiangMathieu} derived exact reformulations of distributionally robust
linear chance constraints for $\alpha$-unimodal distributions with prescribed
first and second moments and an arbitrary displacement of the mean from the mode.
Their results, however, concern probabilities of half-spaces obtained through
one-dimensional projections and do not provide a radial Gauss bound for
$\probab{\lVert X-\nu\rVert\geqslant r}$.

More recently, Shang et al.~\cite{Shang}
derived a closed-form generalized Gauss bound for the probability
of an $\alpha$-unimodal random vector lying outside an ellipsoid.
For 
a ball centered at the mode $\nu$, their bound, 
expressed in terms of the function \eqref{eq:Stellato-falp}, 
reduces to 
\begin{gather}
\probab{\lVert X - \nu \rVert \geq k \tau}
\leq
f_{\alpha, ds}(k), 
\label{eq:ineq-begin}
\end{gather}
where 
$\tau^2 = \expect{\lVert X - \nu \rVert^2} = \tr{\Sigma} + \lVert m - \nu \rVert^2 > 0$. 
Importantly, their formulation does not require
the mean $m$ to coincide with the mode $\nu$.
The~sharpness of the bound in \cite{Shang} was left open by the authors: 
in Remark~3, Shang et al. wrote that ``one merely attains via Theorem
2 an upper-bound that is not necessarily sharp.''
The authors also explicitly conjectured that 
``the generalized $\alpha$-unimodal Gauss bound is also tight, which will be deferred to further investigation.'' 
However, the conjectured tightness of the bound appears to follow from Stellato's result \eqref{eq:Stellato-main}. 

In the present paper, the sharpness of the bound
\eqref{eq:ineq-begin} for $\alpha=n$ is reestablished constructively 
within the class of star-unimodal distributions.
An explicit parametric family of distributions is constructed
whose tail functions have the bound as their upper envelope:
for every prescribed value of $k$ in \eqref{eq:ineq-begin},
there exists a parameter value for which the corresponding
distribution attains the bound at that point.

A direct probabilistic proof of the bound is also provided,
without recourse to semidefinite programming
or Choquet representations of distributions,
as employed in \cite{Dharmadhikari,StellatoMaster,GaussViaSemidef,Shang}.
The proof technique was inspired by \cite{Sellke,Pukelsheim}: 
for the radial distribution function of a star-unimodal random vector,
a family of majorants is constructed.
These majorants yield a lower bound for the associated quantile function,
which, in turn, is related to the second moment about the mode.

In this paper, a bound is considered for the probability
of a random vector lying outside a ball centered at the mode.
This choice is motivated by the fact that an analogous bound
of the form \eqref{eq:Stellato-main} 
for an arbitrary ellipsoid centered at the mode $\nu$
and defined by a matrix $C\in\mathbb{S}_{++}^n$
can be derived by applying the affine transformation
$\xi=C^{1/2}(X-\nu)$,
which preserves star-unimodality.

The paper is organized as follows.
Section~\ref{seq:Ozenka} establishes that the radial distribution functions 
of star-unimodal random vectors admit majorants of a certain form.
Section~\ref{seq:Th} contains the proof of the main inequality.
Section~\ref{seq:Non} is devoted to proving the sharpness of the inequality.
The Conclusion presents several observations
concerning the family of extremal distributions
and the properties of the bound \eqref{eq:ineq}.

\textbf{Artificial intelligence (AI) use disclosure.}
ChatGPT (OpenAI) was used in the preparation of this manuscript
for publication, in particular to identify errors in the draft and 
gaps 
in the proofs,
as well as to assist with translation into English
and language polishing.
Its feedback was particularly helpful in revising
the proof of Lemma~\ref{th:est-u-2}.
All AI-generated suggestions incorporated into the manuscript
were manually checked by the author,
who takes full responsibility for the content
and mathematical results of the paper.

\section{Majorants for Radial Distribution Functions
of Star-Unimodal Random Vectors}\label{seq:Ozenka}

Throughout this section, star-unimodality is understood
with respect to the mode $\nu = 0$, and such random vectors will simply be referred to
as {\it star-unimodal}, without explicit reference to this point.

In Definition \ref{def:star}, the statement that a distribution belongs to the weak closure
of the convex hull of a family of distributions means that the probability measure $\mathsf{P}$
can be approximated weakly by probability measures $\mathsf{P}_k$
belonging to the convex hull of the family under consideration.
Let the probability measures $\mathsf{P}_k$ and $\mathsf{P}$ be defined on the same metric space $E$
equipped with its Borel $\sigma$-algebra.
Weak convergence of probability measures is defined as follows 
\cite[p.~7]{Billingsley}:

\begin{definition} \label{def:weak}
A sequence of probability measures $\mathsf{P}_k$ is said to converge weakly
to a probability measure $\mathsf{P}$
(denoted by $\mathsf{P}_k \xrightarrow[]{w} \mathsf{P}$)
if, for every bounded continuous function $f \colon E \to \mathbb{R}$,
\begin{gather*}
    \int_E f(x) \mathsf{P}_k(dx)
    \to
    \int_E f(x) \mathsf{P}(dx).
\end{gather*}
\end{definition}

In what follows, a family of majorants is first established for the distribution functions
of random variables $U(A)$ uniformly distributed on star-shaped sets $A$,
and is then extended, by a limiting argument, to star-unimodal distributions.

Throughout the paper, the sets $A$ defining the uniform
distributions $\mathsf{P}_{U(A)}$ are assumed to be Borel,
star-shaped with respect to the mode $\nu$ (in this section $\nu = 0$), 
and to satisfy
$0 < \vol{A} < \infty$, where $\vol{\cdot}$ denotes Lebesgue measure in $\mathbb{R}^n$.

If sets with $\lambda_n(A) = 0$ or $\lambda_n(A) = \infty$ are to be considered,
an additional convention for the notion of a uniform distribution would be required.
Such limiting cases are not defined directly here.
Instead, in the limiting arguments considered below, they may be replaced
by suitably chosen sequences of sets~$A_k$ satisfying
$0 < \lambda_n(A_k) < \infty$ and
$\lambda_n(A_k) \to 0$ or $\lambda_n(A_k) \to \infty$, respectively,
while the assumptions imposed above can also be imposed on each $A_k$.

The uniformly distributed random variable $U(A)$ is absolutely continuous and has density 
$f_{U(A)}(x) = \ind{A}{x} / \vol{A}$, 
where $\indsymb{A}$ denotes the indicator function of the set $A$.
For the balls
$B_r = \left\{ x \colon \lVert x \rVert \leq r \right\}$,
the radial distribution function $F_{U(A)}(r)$ is given by
\begin{gather*}
F_{U(A)}(r)
=
\frac{1}{\vol{A}} \int_{B_r} \ind{A}{x} \, d\vol{x}
=
\frac{\vol{A \cap B_r}}{\vol{A}}.
\end{gather*}

The integral can be written in spherical coordinates $(\rho,s)$,
where $\rho \in [0,\infty)$ is the radial coordinate and $s$ is a point on the unit sphere $S_1$.
Consider the continuous mapping
$\Phi \colon [0,\infty) \times S_1 \to \mathbb{R}^n$,
$\Phi(\rho,s)=\rho s$.
Since $A$ is Borel, its preimage $\Phi^{-1}(A)$ is also Borel.
Hence the function
$(\rho,s) \mapsto \rho^{n-1}\ind{A}{\rho s}$
is measurable, and
\begin{gather*}
F_{U(A)}(r)
=
\frac{1}{\vol{A}}
\int_{[0,r] \times S_1}
\ind{A}{\rho s} \rho^{n-1}
\, d\left(\lambda_1 \otimes \areasymb[S_1]\right)(\rho,s).
\end{gather*}
Here, $\areasymb[S_1]$ denotes the restriction 
$\mathcal{H}^{n-1}\left.\right|_{S_1}$
of the $(n-1)$-dimensional Hausdorff measure to the unit sphere $S_1$
\cite[p.~171, 2.10.2]{FedererEn}.

Since $F_{U(A)}(r)<\infty$, the nonnegative integrand is integrable on
$[0,r]\times S_1$ with respect to
$\lambda_1 \otimes \areasymb[S_1]$.
Therefore, by the Fubini--Tonelli theorem \cite[Theorem~2.37, p.~67]{Folland},
the integral over $[0,r]\times S_1$ 
can be written as an iterated integral:
\begin{gather}
F_{U(A)}(r)
=
\frac{1}{\vol{A}}
\int_0^r
\left(
\int_{S_1}
\ind{A}{\rho s}\rho^{n-1}
\, d\area[S_1]{s}
\right)
\, d\lambda_1(\rho).
\label{eq:FrA}
\end{gather}

Thus, the inner integral
\begin{gather*}
g_{U(A)}(\rho)
=
\int_{S_1}
\ind{A}{\rho s} \rho^{n-1}
\, d\area[S_1]{s} 
\end{gather*}
is a measurable function of $\rho$ that is integrable on every bounded interval.
Moreover, for every $0 < \rho < \infty$,
\begin{gather*}
0 \leq g_{U(A)}(\rho)
\leq
\rho^{n-1}\area[S_1]{S_1} 
<
\infty.
\end{gather*}

By the homogeneity of the $(n-1)$-dimensional Hausdorff measure under scaling, 
for $r > 0$,  
\begin{gather*}
g_{U(A)}(r) 
= 
\int_{s \in S_1} \ind{A}{r s} r^{n - 1} d\area[S_1]{s}
= 
\int_{s \in S_r} \ind{A}{s} d\area[S_r]{s}
=
\area[S_r]{A^s_r}.  
\end{gather*}
Here, $A^s_r = A \cap S_r$ is the portion of the sphere $S_r$ contained in $A$.
In what follows, the superscript 
specifying the sphere $S_r$
will be omitted from the notation $\areasymb[S_r]$
whenever the sphere is clear from the argument.

\begin{lemma}\label{th:est-u-2}
For the radial distribution function
$F_{U(A)}(r) = \mathsf{P}_{U(A)}(B_r)$,
there exists a family of majorants $\varphi(r,r_0)$,
parametrized by a reference point $r_0$, such that
\begin{gather*}
\forall r_0 > 0, \; r \in [0,\infty),
\qquad
F_{U(A)}(r) \leq \varphi(r,r_0),
\qquad
F_{U(A)}(r_0) = \varphi(r_0,r_0),
\end{gather*}
and having the form
\begin{gather}
\varphi(r,r_0)
=
a(r_0) + b(r_0)\,r^n,
\label{eq:est-rn-u}
\end{gather}
where the coefficients $a(r_0)$ and $b(r_0)$ satisfy the bounds
\begin{gather*}
a(r_0) \in [0,1],
\qquad
b(r_0) \in [0,1/r_0^n],
\end{gather*}
uniformly over all sets $A$.
\end{lemma}

\begin{proof}
Fix a reference value $r_0>0$.
Since the set $A$ is star-shaped with respect to the origin,
\begin{gather*}
\forall s \in S_1, \; r_1 \leq r_0 \leq r_2,
\qquad
\ind{A}{r_1 s}
\geq
\ind{A}{r_0 s}
\geq
\ind{A}{r_2 s}.
\end{gather*}
Consequently, the following bounds hold for $g_{U(A)}(r)$.
For $r \leq r_0$,
\begin{multline*}
g_{U(A)}(r)
=
\int_{s \in S_1}
\ind{A}{r s} r^{n - 1}
d\sigma_{n - 1}(s)
\\ \geq
\frac{r^{n - 1}}{r_0^{n - 1}}
\int_{s \in S_1}
\ind{A}{r_0 s} r_0^{n - 1}
d\sigma_{n - 1}(s)
=
\frac{r^{n - 1}}{r_0^{n - 1}}
\area{A^s_{r_0}}.
\end{multline*}
For $r \geq r_0$, the inequality is reversed:
\begin{gather*}
g_{U(A)}(r)
\leq
\frac{r^{n - 1}}{r_0^{n - 1}}
\area{A^s_{r_0}}.
\end{gather*}

For the following inequality, it is important to note that when $r<r_0$,
the orientation of the integral is reversed, so that the lower bound for
$g_{U(A)}$ yields an upper bound for the integral.
Thus, using \eqref{eq:FrA}, for arbitrary $r\geq 0$,
\begin{multline}
F_{U(A)}(r)
=
F_{U(A)}(r_0)
+
\frac{1}{\vol{A}}
\int_{r_0}^r g_{U(A)}(\rho)\,d\lambda_1(\rho)
\\ \leq
F_{U(A)}(r_0)
+
\frac{1}{\vol{A}}
\int_{r_0}^r
\frac{\rho^{n - 1}}{r_0^{n - 1}}
\area{A^s_{r_0}}
\,d\lambda_1(\rho)
\\ =
F_{U(A)}(r_0)
-
\frac{r_0\area{A^s_{r_0}}}{n\vol{A}}
+
\frac{r^n\area{A^s_{r_0}}}
{n r_0^{n - 1}\vol{A}}.
\label{eq:est-FrA}
\end{multline}

The right-hand side of \eqref{eq:est-FrA} satisfies the required properties
of $\varphi(r,r_0)$ and has the form \eqref{eq:est-rn-u}, with
\begin{gather*}
a(r_0)
=
F_{U(A)}(r_0)
-
\frac{r_0\area{A^s_{r_0}}}{n\vol{A}},
\qquad
b(r_0)
=
\frac{\area{A^s_{r_0}}}
{n r_0^{n - 1}\vol{A}}.
\end{gather*}
It follows immediately that $b(r_0)\geq 0$.

Setting $r=0$ in \eqref{eq:est-FrA} gives
$0 \leq F_{U(A)}(0) \leq a(r_0)$.
Together with
$a(r_0)\leq F_{U(A)}(r_0)\leq 1$,
this proves that $a(r_0)\in[0,1]$.
Finally, the bound on $b(r_0)$ follows from
\begin{gather*}
0
\leq
F_{U(A)}(r_0)
=
a(r_0)+b(r_0)r_0^n
\leq
1,
\end{gather*}
together with $b(r_0)\geq0$ and $a(r_0)\in[0,1]$.
\end{proof}

\begin{theorem} \label{th:star-uni-major}
Let $X$ be a star-unimodal random $n$-vector.
Then its radial distribution function $F(r) = \mathsf{P}(B_r)$ 
is continuous for $r \in (0,\infty)$ and admits a family of majorants
$\varphi(r,r_0)$ such that
\begin{gather}
\forall r_0 > 0, \; r \in [0,\infty),
\qquad
F(r) \leq \varphi(r,r_0),
\qquad
F(r_0) = \varphi(r_0,r_0),
\label{eq:F-app}
\end{gather}
of the form
\begin{gather}
\varphi(r,r_0)
=
a(r_0) + b(r_0)\,r^n,
\label{eq:gtangent}
\end{gather}
where
$a(r_0) \in [0,1]$ and
$b(r_0) \in [0,1/r_0^n]$.
\end{theorem}

\begin{proof}

{\it Part 1.}
By Definition \ref{def:star}, the probability measure $\mathsf{P}$
associated with the random variable $X$
is the weak limit, in the sense of Definition \ref{def:weak},
of a sequence of probability measures
$\mathsf{P}_k \xrightarrow{w} \mathsf{P}$,
where each $\mathsf{P}_k$ is a finite convex combination
of uniform distributions on Borel 
star-shaped sets $A_{kd}$ satisfying 
$0 < \vol{A_{kd}} < \infty$.
Thus, for every Borel set $C \subset \mathbb{R}^n$,
\begin{gather*}
\mathsf{P}_k(C)
=
\sum \limits_{d = 1}^{D_k}
\alpha_{kd}\mathsf{P}_{kd}(C),
\qquad
\alpha_{kd} \in [0,1],
\quad
\sum \limits_{d = 1}^{D_k}\alpha_{kd}=1,
\quad
D_k \in \mathbb{N},
\end{gather*}
where each $\mathsf{P}_{kd}$ is the uniform distribution on the corresponding set $A_{kd}$.

By the Portmanteau theorem \cite[Theorem~2.1, pp.~16--17]{Billingsley},
weak convergence
$\mathsf{P}_k \xrightarrow{w} \mathsf{P}$
implies convergence on all continuity sets of $\mathsf{P}$:
\begin{gather}
\mathsf{P}_k(C) \to \mathsf{P}(C)
\qquad
\forall C \colon \; \mathsf{P}(\partial C)=0.
\label{eq:conv-in-main}
\end{gather}
where $\partial C$ denotes the boundary of $C$.
Thus, for every set $C$ whose boundary has probability zero,
the numerical sequence $\mathsf{P}_k(C)$ converges to $\mathsf{P}(C)$.

We are interested in the radial distribution function
$F(r)=\mathsf{P}(B_r)$
and therefore consider the balls $B_r$ as the sets $C$ in
\eqref{eq:conv-in-main}.
As the distribution function of the random variable $\lVert X\rVert$,
the function $F$ is right-continuous at every point $r_0$
\cite[p.~256]{BillingsleyMeasure}. 
Thus, continuity at $r_0$ reduces to left-continuity.

Since
$B_{r_0}=B^o_{r_0}\cup S_{r_0}$ 
(here, $B^o_{r_0} = \left\{x \, \colon \, \lVert x \rVert < r_0 \right\}$ denotes the open ball) 
and
$B^o_{r_0}\cap S_{r_0}=\varnothing$,
we have
\begin{gather*}
\mathsf{P}(B_{r_0})
=
\mathsf{P}(B^o_{r_0})
+
\mathsf{P}(S_{r_0}),
\end{gather*}
and hence
\begin{gather*}
\mathsf{P}(\partial B_{r_0})
=
\mathsf{P}(S_{r_0})
=
\mathsf{P}(B_{r_0})
-
\mathsf{P}(B^o_{r_0})
=
F(r_0)
-
\lim_{r \uparrow r_0}F(r).
\end{gather*}

Therefore, at every continuity point $r_0$ of $F$,
$\mathsf{P}(\partial B_{r_0})=0$,
and it follows from \eqref{eq:conv-in-main} that
\begin{gather*}
F_k(r_0)
=
\mathsf{P}_k(B_{r_0})
\to
\mathsf{P}(B_{r_0})
=
F(r_0),
\end{gather*}
where $F_k$ denotes the radial distribution function associated with
$\mathsf{P}_k$.

We now prove that every $r_0>0$ is a continuity point of $F$.

{\it Part 2.}
Each measure $\mathsf{P}_k$ is a finite convex combination of measures $\mathsf{P}_{kd}$,
and for each of them the radial distribution function
$F_{kd}(r) = \mathsf{P}_{kd}(B_r)$
satisfies the bound of Lemma~\ref{th:est-u-2} 
with the corresponding majorant family $\varphi_{k d}(\cdot, r_0)$.
Since the bound on the coefficient $b(r_0)$ in that lemma is uniform over all sets
on which the uniform distributions $\mathsf{P}_{kd}$ are defined,
the corresponding estimate is preserved under finite convex combinations.
Therefore, for all $r \geq r_0 > 0$,
\begin{multline}
F_k(r)
=
\sum \limits_{d = 1}^{D_k} \alpha_{kd} F_{kd}(r)
\leq
\sum \limits_{d = 1}^{D_k}
\alpha_{kd}
\left(
	F_{k d}(r_0) + \varphi_{k d}(r, r_0) - \varphi_{k d}(r_0, r_0)
\right) 
\\ =
F_k(r_0)
+
\sum \limits_{d = 1}^{D_k}
\alpha_{kd}
b_{kd}(r_0)\left(r^n-r_0^n\right)
\leq
F_k(r_0)
+
\frac{r^n-r_0^n}{r_0^n}.
\label{eq:est-pown}
\end{multline}
Here, the uniform bound on the coefficient $b(r_0)$ from
Lemma~\ref{th:est-u-2} has been used.

Suppose that the radial distribution function $F$ of $X$ has a jump of size
$\varepsilon>0$ at a point $r_0$, that is,
$F(r_0)=\lim_{r\uparrow r_0}F(r)+\varepsilon$.
Since a distribution function has at most countably many discontinuities
\cite[p.~256]{BillingsleyMeasure},
for every $\kappa>1$ there exist points
$r_1 \in (r_0/\kappa,r_0)$ and
$r_2 \in (r_0,\kappa r_0)$
at which $F$ is continuous. 

Since $F$ is continuous at $r_1$ and $r_2$,
the convergence on continuity sets yields
\begin{gather*}
F_k(r_1)
=
\mathsf{P}_k(B_{r_1})
\to
\mathsf{P}(B_{r_1})
=
F(r_1),
\;
F_k(r_2)
=
\mathsf{P}_k(B_{r_2})
\to
\mathsf{P}(B_{r_2})
=
F(r_2).
\end{gather*}
For these two convergent sequences, there exists a common index $K$
such that, for all $k>K$,
\begin{gather*}
\lvert F_k(r_1)-F(r_1)\rvert<\frac{\varepsilon}{3},
\qquad
\lvert F_k(r_2)-F(r_2)\rvert<\frac{\varepsilon}{3}.
\end{gather*}
Since $F$ is nondecreasing and has a jump of size $\varepsilon$ at $r_0$,
we have
\begin{gather*}
F(r_2)-F(r_1)\geq\varepsilon,
\end{gather*}
and therefore, for all $k>K$,
\begin{gather*}
F_k(r_2)-F_k(r_1)>\frac{\varepsilon}{3}.
\end{gather*}

On the other hand, by \eqref{eq:est-pown},
\begin{gather*}
F_k(r_2)-F_k(r_1)
\leq
\frac{r_2^n-r_1^n}{r_1^n}
=
\left(\frac{r_2}{r_1}\right)^n-1
<
\left(
\frac{\kappa r_0}{r_0/\kappa}
\right)^n-1
=
\kappa^{2n}-1.
\end{gather*}
Choosing
$1<\kappa<\left(1+\frac{\varepsilon}{3}\right)^{1/(2n)}$
gives
\begin{gather*}
F_k(r_2)-F_k(r_1)<\frac{\varepsilon}{3},
\end{gather*}
which is a contradiction.

{\it Part 3.}
Consider an arbitrary point $r_0 > 0$.
By Part~2, the function $F$ is continuous at $r_0$,
and therefore
$F_k(r_0) \to F(r_0)$.

By Lemma~\ref{th:est-u-2}, for an arbitrary point $r \geq 0$,
\begin{gather*}
F_k(r)
=
\sum \limits_{d = 1}^{D_k} \alpha_{k d} F_{k d}(r)
\leq
\sum \limits_{d = 1}^{D_k}
\alpha_{k d}
\bigl(
a_{k d}(r_0) + b_{k d}(r_0) r^n
\bigr)
=
a_k(r_0) + b_k(r_0) r^n,
\end{gather*}
where
\begin{gather*}
a_k(r_0)
=
\sum \limits_{d = 1}^{D_k}
\alpha_{k d}\,a_{k d}(r_0),
\qquad
b_k(r_0)
=
\sum \limits_{d = 1}^{D_k}
\alpha_{k d}\,b_{k d}(r_0).
\end{gather*}

The upper and lower bounds on the coefficients $a(r_0)$ and $b(r_0)$
in Lemma~\ref{th:est-u-2}
are independent of the particular uniformly distributed random variable $U(A)$
and are therefore preserved under finite convex combinations.
Thus, for every $k$,
$a_k(r_0) \in [0,1]$ and
$b_k(r_0) \in [0,1/r_0^n]$.

Since the sequence $a_k(r_0)$ takes values in the compact interval $[0,1]$,
it has a convergent subsequence
$a_{k_l}(r_0) \to a(r_0)$.
The corresponding subsequence $b_{k_l}(r_0)$ also converges to some limit $b(r_0)$,
because for every $k_l$,
\begin{gather*}
b_{k_l}(r_0)
=
\frac{F_{k_l}(r_0)-a_{k_l}(r_0)}{r_0^n},
\end{gather*}
while
$F_{k_l}(r_0) \to F(r_0)$ and
$a_{k_l}(r_0) \to a(r_0)$.

The limiting coefficients $a(r_0)$ and $b(r_0)$ need not be unique.
If several limiting pairs are possible, any one of them may be chosen.

Now consider an arbitrary point $r \in (0,\infty)$.
The limiting distribution function $F$ is continuous at $r$,
and hence, by Part~1,
$F_{k_l}(r) \to F(r)$.
For every $l$,
\begin{gather*}
F_{k_l}(r)
\leq
a_{k_l}(r_0) + b_{k_l}(r_0) r^n.
\end{gather*}
Passing to the limit preserves the inequality, and therefore
\begin{gather*}
F(r)
\leq
a(r_0) + b(r_0) r^n.
\end{gather*}
Moreover,
\begin{gather*}
b(r_0)
=
\frac{F(r_0)-a(r_0)}{r_0^n},
\end{gather*}
and hence
\begin{gather*}
F(r_0)
=
a(r_0)+b(r_0)r_0^n
=
\varphi(r_0,r_0).
\end{gather*}

For $r=0$, the required inequality follows by right-continuity of the distribution function $F$:
\begin{gather*}
F(0)
=
\lim_{r \downarrow 0} F(r)
\leq
\lim_{r \downarrow 0}
\bigl(a(r_0)+b(r_0)r^n\bigr)
=
a(r_0)
=
\varphi(0,r_0).
\end{gather*}

\end{proof}

\begin{corollary} \label{th:not-zero}
Let $X$ be a star-unimodal random variable.
Then
$\mathsf{P}(B_r) > 0$
for every $r > 0$.
\end{corollary}

\begin{proof}
Suppose that for some $r_0 > 0$,
\begin{gather*}
p \triangleq 
\mathsf{P}(B_{r_0}) = 0.
\end{gather*}
Then there exists a majorant $\varphi(r,r_0)$
with coefficients
$a(r_0) \in [0,1]$ and
$b(r_0) \in [0,1/r_0^n]$
such that
\begin{gather*}
\varphi(r_0,r_0)
=
a(r_0)+b(r_0)r_0^n
=
0.
\end{gather*}
Since both coefficients are nonnegative, this implies
$a(r_0)=b(r_0)=0$.
Hence
$\varphi(r,r_0)=0$
for all $r \in [0,\infty)$.
This contradicts the fact that $\varphi(r,r_0)$ majorizes the distribution function $F(r)$,
since
$\lim_{r\to\infty}F(r)=1$.
\end{proof}

\begin{corollary} \label{th:b-gth-0}
If $F(r_0)<1$, then the coefficient $b(r_0)$
of the majorant $\varphi(r,r_0)$ in \eqref{eq:gtangent}
satisfies
$b(r_0)>0$.
\end{corollary}

\begin{proof}
Indeed, suppose that $b(r_0)=0$.
Then
$\varphi(r,r_0)=a(r_0)$
for all $r \in [0,\infty)$.
Since
$\lim_{r\to\infty}F(r)=1$
and
$\varphi(r,r_0)\geq F(r)$,
we must have
$a(r_0)\geq 1$.
Together with
$a(r_0)\in[0,1]$,
this gives
$a(r_0)=1$.
However,
\begin{gather*}
\varphi(r_0,r_0)
=
F(r_0)
<
1,
\end{gather*}
which is a contradiction.
\end{proof}

\begin{figure}
\centering
\includegraphics[]{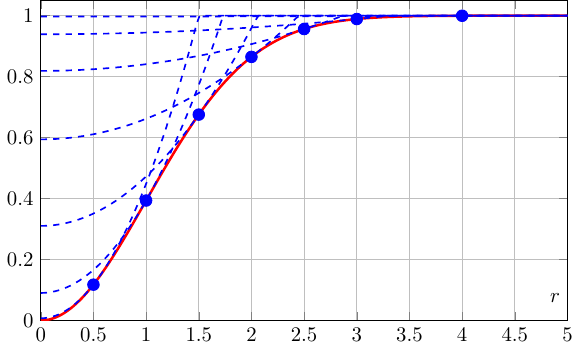}
\caption{The Rayleigh distribution function
$F(r) = 1 - e^{-r^2/2}$
and its majorants $\varphi(r,r_0)$ of the form \eqref{eq:gtangent},
constructed for different reference points $r_0$.}
\label{fig:rayleigh}
\end{figure}

Figure~\ref{fig:rayleigh} illustrates the functions $\varphi(r,r_0)$ of the form \eqref{eq:gtangent}
for the distribution function
$F(r) = 1 - e^{-r^2/2}$
of a Rayleigh random variable, that is, the Euclidean norm of a standard
two-dimensional Gaussian random vector.
The original distribution function is shown in red,
while the functions $\varphi(r,r_0)$ of the form \eqref{eq:gtangent}
are shown by blue dashed curves.
For each $\varphi(r,r_0)$, the point of tangency $(r_0,F(r_0))$
is marked by a solid circle.
The figure illustrates that, although the distribution function is neither convex nor concave,
each function $\varphi(r,r_0)$ majorizes $F(r)$.

\section{Gauss Inequality in $\mathbb{R}^n$}\label{seq:Th}

\begin{theorem} \label{th:gauss-Rn}
Let $X$ be a star-unimodal random vector in $\mathbb{R}^n$ with mode $\nu$.
Let $\tau^2 = \expect{\lVert X - \nu \rVert^2}$ and suppose that $0 < \tau^2 < \infty$.
Then the following inequality holds:
\begin{gather}
\probab{\lVert X - \nu \rVert \geq r}
\leq
\begin{cases}
1 -
\left( \frac{n}{n + 2} \right)^{\frac{n}{2}}
\frac{r^n}{\tau^n}
, &
0 \leq r \leq
k^* \tau
, \\
\left( \frac{2}{n + 2} \right)^{\frac{2}{n}}
\frac{\tau^2}{r^2}
, &
r \geq
k^* \tau, 
\end{cases}
\label{eq:ineq} 
\end{gather}
where 
\begin{gather}
k^* = \left( \tfrac{2}{n + 2} \right)^{\frac{1}{n}}
\left( \tfrac{n + 2}{n} \right)^{\frac{1}{2}}. 
\label{eq:k-transit}
\end{gather}
\end{theorem}

\begin{proof}
Without loss of generality, assume $\nu = 0$. 
Consider the radial distribution function
$F(r) = \mathsf{P}(B_r)$
for the nested family of balls
$B_r = \left\{ x \colon \lVert x \rVert \leq r \right\}$,
and define the quantile function by
\begin{gather*}
q(p)
=
\inf \left\{ r \geq 0 \colon F(r) \geq p \right\}.
\end{gather*}

Choose an arbitrary point $r_0>0$ such that
$p_0 \triangleq F(r_0)<1$.
If no such point exists, then $F(r)=1$ for every $r>0$, which implies
$X=0$ almost surely and hence $\tau=0$.
This degenerate case is excluded by assumption.
For this point $r_0$, Theorem~\ref{th:star-uni-major} provides
a majorant $\varphi(r,r_0)$ of the form \eqref{eq:gtangent}
with the property \eqref{eq:F-app}. 
By Corollary~\ref{th:not-zero}, we have $p_0>0$. 
By Corollary~\ref{th:b-gth-0}, $F(r_0)=p_0<1$ implies $b(r_0)>0$ in \eqref{eq:gtangent}.
Hence, $\varphi(\cdot,r_0)$ is strictly increasing. Therefore, for every $r<r_0$,
\begin{gather*}
F(r)
\leq
\varphi(r,r_0)
<
\varphi(r_0,r_0)
=
p_0
=
F(r_0).
\end{gather*}
Consequently, $q_0 \triangleq q(p_0)=r_0$.

Introduce the following approximation of the quantile function:
\begin{gather}
\tilde{q}(p)
=
\inf \left\{ r \geq 0 \colon \varphi(r,r_0) \geq p \right\}
=
\begin{cases}
0, & p \leq a(r_0), \\
\left( \frac{p-a(r_0)}{b(r_0)} \right)^{1/n},
& p>a(r_0).
\end{cases}
\label{eq:q-app-expr}
\end{gather}
By \eqref{eq:F-app},
\begin{gather}
\tilde{q}(p) \leq q(p),
\qquad
\tilde{q}(p_0) = r_0 = q(p_0).
\label{eq:q-app}
\end{gather}

The second moment about the origin can be represented as
\begin{gather*}
\tau^2
=
\int_0^\infty r^2 \, dF(r)
=
\int_0^1 q(p)^2 \, dp.
\end{gather*}
Using \eqref{eq:q-app}, we obtain
\begin{gather}
\tau^2
=
\int_0^1 q(p)^2 \, dp
\geq
\int_0^1 \tilde{q}(p)^2 \, dp
=
\int_{a(r_0)}^1 \tilde{q}(p)^2 \, dp.
\label{eq:tau-ineq}
\end{gather}
Substituting \eqref{eq:q-app-expr} into the integral gives
\begin{multline*}
\int_{a(r_0)}^1
\tilde{q}(p)^2 \, dp
=
\int_{a(r_0)}^1
\left(
\frac{p-a(r_0)}{b(r_0)}
\right)^{\frac{2}{n}}
dp
= \\ =
\left(
\frac{1}{b(r_0)}
\right)^{\frac{2}{n}}
\int_0^{1-a(r_0)}
\xi^{\frac{2}{n}} \, d\xi
= 
\left(
\frac{1}{b(r_0)}
\right)^{\frac{2}{n}}
\frac{
(1-a(r_0))^{\left(\frac{n+2}{n}\right)}
}{
\frac{n+2}{n}
}.
\end{multline*}

Expressing $b(r_0)$ from
$p_0=a(r_0)+b(r_0)r_0^n$
(see \eqref{eq:F-app}), we obtain
\begin{gather*}
\left(
\frac{1}{b(r_0)}
\right)^{\frac{2}{n}}
=
\frac{q_0^2}
{(p_0-a(r_0))^{2/n}},
\end{gather*}
and therefore
\begin{gather*}
\int_{a(r_0)}^1
\tilde{q}(p)^2 \, dp
=
q_0^2
\left(\frac{n}{n+2}\right)
\frac{
(1-a(r_0))^{\left(\frac{n+2}{n}\right)}
}{
(p_0-a(r_0))^{\frac{2}{n}}
}.
\end{gather*}
Substituting this expression into \eqref{eq:tau-ineq}
yields the following upper bound on~$q_0^2$:
\begin{gather}
q_0^2
\leq
\tau^2
\left(\frac{n+2}{n}\right)
\cfrac{
\left(p_0-a(r_0)\right)^{\frac{2}{n}}
}{
(1-a(r_0))^{\left(\frac{n+2}{n}\right)}
}.
\label{eq:quantile-p1}
\end{gather}

This inequality can be interpreted as an upper bound on the value
$q(p_0)$ of the quantile function in terms of the probability $p_0$.
The right-hand side of \eqref{eq:quantile-p1} contains the unknown coefficient
$a(r_0)$.
Its presence reflects the variety of possible distribution functions $F$.
Since $\varphi(r,r_0)$ is increasing,
\begin{gather*}
a(r_0)
=
\varphi(0,r_0)
\leq
\varphi(r_0,r_0)
=
p_0.
\end{gather*}
The largest possible upper bound for the quantile is therefore obtained
by maximizing the right-hand side of \eqref{eq:quantile-p1}
over the admissible values of $a(r_0)$.
Define
\begin{gather*}
\zeta(a)
=
\left(\frac{n+2}{n}\right)
\cfrac{
\left(p_0-a\right)^{\frac{2}{n}}
}{
(1-a)^{\left(\frac{n+2}{n}\right)}
}.
\end{gather*}
Its derivative is
\begin{multline*}
\ddiffrac{\zeta}{a}
=
\frac{\left(\frac{n+2}{n}\right)}
{(1-a)^{\left(\frac{2n+4}{n}\right)}}
\\ \times
\left(
-\frac{2}{n}
\left(p_0-a\right)^{\left(\frac{2}{n}-1\right)}
(1-a)^{\left(\frac{n+2}{n}\right)}
+
\left(p_0-a\right)^{\frac{2}{n}}
\frac{n+2}{n}
(1-a)^{\frac{2}{n}}
\right)
\\ =
\left(\frac{n+2}{n}\right)
\frac{
\left(p_0-a\right)^{\left(\frac{2}{n}-1\right)}
(1-a)^{\frac{2}{n}}
}{
(1-a)^{\left(\frac{2n+4}{n}\right)}
}
\left(
-\frac{2}{n}(1-a)
+
\frac{n+2}{n}(p_0-a)
\right).
\end{multline*}
For $a \in [0,p_0)$, the factor preceding the last parentheses
is positive, since $p_0>0$ by Corollary~\ref{th:not-zero}.
Hence, the sign of $\ddiffrac{\zeta}{a}$ is determined by the last factor:
\begin{gather*}
\ddiffrac{\zeta}{a}\leq 0
\; \Leftrightarrow \;
-\frac{2}{n}(1-a)
+
\frac{n+2}{n}(p_0-a)
\leq 0
\; \Leftrightarrow \;
a
\geq
p_0-\frac{2}{n}(1-p_0)
\triangleq
a^*.
\end{gather*}
Clearly, $a^*<p_0$.
Moreover,
\begin{gather*}
a^*>0
\; \Leftrightarrow \;
p_0-\frac{2}{n}(1-p_0)>0
\; \Leftrightarrow \;
p_0>\frac{2}{n+2}.
\end{gather*}

Thus, two cases arise.
If $p_0\leq\frac{2}{n+2}$,
the maximum over $a$ is attained at $a=0$ and equals
\begin{gather*}
\zeta(0)
=
\frac{n+2}{n}
\cfrac{
\left(p_0-0\right)^{\frac{2}{n}}
}{
(1-0)^{\left(\frac{n+2}{n}\right)}
}
=
\frac{n+2}{n}p_0^{\frac{2}{n}}.
\end{gather*}
If $p_0>\frac{2}{n+2}$,
the maximum is attained at $a=a^*$:
\begin{gather*}
\zeta(a^*)
=
\frac{n+2}{n}
\cfrac{
\left(\frac{2}{n}(1-p_0)\right)^{\frac{2}{n}}
}{
\left((1-p_0)\left(1+\frac{2}{n}\right)\right)^{\left(\frac{n+2}{n}\right)}
}
=
\left(\frac{2}{n+2}\right)^\frac{2}{n}
\frac{1}{1-p_0}.
\end{gather*}

Thus, the maximum over $a(r_0)$ in the right-hand side of
\eqref{eq:quantile-p1} has been obtained.
Consequently,
\begin{gather}
q(p_0)
\leq
\begin{cases}
\tau \sqrt{\cfrac{n+2}{n}} \, p_0^\frac{1}{n},
&
p_0 \in [0,\frac{2}{n+2}],
\\
\tau
\left(\cfrac{2}{n+2}\right)^{\frac{1}{n}}
\frac{1}{\sqrt{1-p_0}},
&
p_0 \in (\frac{2}{n+2}, 1).
\end{cases}
\label{eq:quantile}
\end{gather}

Inequality \eqref{eq:ineq} is obtained by rewriting
\eqref{eq:quantile} in terms of the tail probability
$1-p_0=\probab{\lVert X\rVert\geq q_0}$.
The transition point $r^* = k^* \tau$ at which the two expressions
on the right-hand side of \eqref{eq:ineq} coincide
is obtained by substituting
$p_0^*=2/(n+2)$
into the right-hand side of \eqref{eq:quantile}:
\begin{gather*}
r^*
=
\tau
\left(\cfrac{2}{n+2}\right)^{\frac{1}{n}}
\left(\cfrac{n+2}{n}\right)^{\frac{1}{2}} 
= k^* \tau.
\end{gather*}
\end{proof}

\section{Sharpness of the Inequality}\label{seq:Non}

Consider the following family of random variables $X_{p_0}$:
with probability $p_0 < 1$, the random variable is concentrated at the origin,
while with probability $1-p_0$ it is uniformly distributed on the ball $B_d$ of radius $d > 0$.
Equivalently, its distribution is
\begin{gather}
\mathsf{P}_{X_{p_0}}
=
p_0 \delta_0
+
(1-p_0)\mathsf{P}_{U(B_d)}.
\label{eq:ext-dist}
\end{gather}
The Dirac measure $\delta_0$ is star-unimodal,
being the weak limit of uniform distributions
on balls with radii tending to zero.
Hence, by convexity of the class of star-unimodal
distributions, so is $\mathsf{P}_{X_{p_0}}$.

The volume of the ball $B_d$ and the surface area of the sphere $S_d$
of radius $d$ in $\mathbb{R}^n$ are given by
\cite[(5.19.4)]{NIST:DLMF}
\begin{gather*}
\vol{B_d}
=
\frac{\pi^{n/2}}{\Gamma(n/2+1)}d^n,
\qquad
\area{S_d}
=
\frac{2\pi^{n/2}}{\Gamma(n/2)}d^{n-1},
\end{gather*}
where $\Gamma$ denotes the Gamma function.

The radial density of the second component is
\begin{gather*}
f_r(r)
=
\cfrac{\area{S_r}}{\vol{B_d}}
=
\cfrac{2\Gamma(n/2+1)r^{n-1}}{\Gamma(n/2)d^n}
=
\cfrac{n r^{n-1}}{d^n},
\qquad
r \leq d,
\end{gather*}
and
\begin{gather*}
f_r(r)=0,
\qquad
r>d.
\end{gather*}
Here, the recurrence relation
$\Gamma(x+1)=x\Gamma(x)$
\cite[(5.5.1)]{NIST:DLMF}
has been used.

The second moment of $X_{p_0}$ about the origin is
\begin{multline*}
\tau^2
=
(1-p_0)
\int_0^\infty r^2 f_r(r)\,dr
+
0^2p_0
\\ =
\cfrac{n(1-p_0)}{d^n}
\int_0^d r^{n+1}\,dr
=
(1-p_0)\frac{n}{n+2}d^2.
\end{multline*}

\begin{figure}
\centering
\includegraphics[]{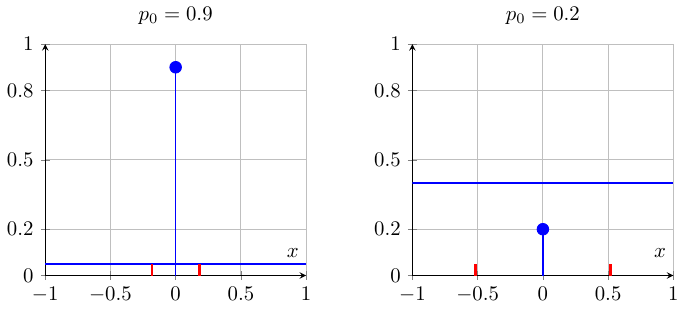}
\caption{Two one-dimensional examples of $X_{p_0}$ for $d=1$:
$p_0=0.9$ (left) and $p_0=0.2$ (right).
The red vertical ticks mark the endpoints of the interval $(-\tau,\tau)$.}
\label{fig:xp0}
\end{figure}

Figure~\ref{fig:xp0} shows two one-dimensional examples of $X_{p_0}$
with $p_0=0.9$ (left) and $p_0=0.2$ (right), for $d=1$.
The blue point at the origin represents the point mass with probability $p_0$.
The blue line represents the density of the absolutely continuous component.
The vertical axis is used both for the probability mass at the origin
and for the value of the density.
The red vertical ticks indicate the endpoints of the interval $(-\tau,\tau)$,
where
$\tau^2=(1-p_0)/3$
for the corresponding distribution $X_{p_0}$.

\begin{theorem}\label{th:env}
For every $k' > 0$, there exists $p_0 \in [0,1)$ such that the normalized tail function
\begin{gather*}
T_{p_0}(k)
=
\probab{\lVert X_{p_0}\rVert \geq k\tau}
\end{gather*}
attains the right-hand side of inequality \eqref{eq:ineq},
written in terms of the normalized radius $k=r/\tau$, at the point $k'$.
Thus, the bound is the upper envelope of the family
of tail functions $T_{p_0}$.
\end{theorem}

\begin{proof}
From the expression for the second moment, we obtain
\begin{gather*}
d
=
\sqrt{\frac{n+2}{(1-p_0)n}}\,\tau.
\end{gather*}

For $0<r<d$, the tail probability of $X_{p_0}$ is
\begin{multline*}
\probab{\lVert X_{p_0}\rVert \geq r}
=
(1-p_0)
\left(
1-\frac{\vol{B_r}}{\vol{B_d}}
\right)
=
(1-p_0)
\left(
1-\frac{r^n}{d^n}
\right)
\\ =
(1-p_0)
-
(1-p_0)^{\frac{n+2}{2}}
\left(\frac{n}{n+2}\right)^{\frac{n}{2}}
\frac{r^n}{\tau^n}.
\end{multline*}
Introducing the normalized radius $k=r/\tau$, we obtain, for $k \in (0, d / \tau)$, 
\begin{gather}
T_{p_0}(k)
=
(1-p_0)
-
(1-p_0)^{\frac{n+2}{2}}
\left(\frac{n}{n+2}\right)^{\frac{n}{2}}
k^n.
\label{eq:p-flat}
\end{gather}

Recall that the transition point between the two branches of
\eqref{eq:ineq} in the normalized variable $k$ is given by \eqref{eq:k-transit}: 
\begin{gather*}
k^*
=
\left(\frac{2}{n+2}\right)^{\frac{1}{n}}
\left(\frac{n+2}{n}\right)^{\frac{1}{2}}
.
\end{gather*}

First, compare \eqref{eq:p-flat} with the first branch of
\eqref{eq:ineq}.
For $p_0=0$, the two expressions coincide:
\begin{gather*}
T_0(k)
=
1-
\left(\frac{n}{n+2}\right)^{\frac{n}{2}}k^n.
\end{gather*}
Hence, for every $k'\in(0,k^*]$, the choice $p_0=0$
attains the bound at $k'$.

For completeness, consider $p_0>0$ and define the difference
\begin{multline*}
\zeta(k,p_0)
\triangleq
\left(
1-
\left(\frac{n}{n+2}\right)^{\frac{n}{2}}k^n
\right)
-
T_{p_0}(k)
\\ =
p_0
+
\left(
(1-p_0)^{\frac{n+2}{2}}-1
\right)
\left(\frac{n}{n+2}\right)^{\frac{n}{2}}k^n.
\end{multline*}
The inequality $\zeta(k,p_0)>0$ holds whenever
\begin{gather*}
0<k<
\left(\frac{n+2}{n}\right)^{\frac{1}{2}}
\left(
\frac{p_0}{
1-(1-p_0)^{\frac{n+2}{2}}
}
\right)^{\frac{1}{n}}
\triangleq k^{**}.
\end{gather*}
To show that $k^{**}>k^*$, it is sufficient to prove
\begin{gather*}
\frac{p_0}{
1-(1-p_0)^{\frac{n+2}{2}}
}
>
\frac{2}{n+2}.
\end{gather*}
Equivalently, define
\begin{gather*}
\xi(p_0)
\triangleq
p_0
-
\frac{2}{n+2}
\left(
1-(1-p_0)^{\frac{n+2}{2}}
\right).
\end{gather*}
We have $\xi(0)=0$, while, for $p_0\in(0,1)$, 
\begin{gather*}
\ddif{\xi(p_0)}{p_0}
=
1-(1-p_0)^{\frac{n}{2}}
>
0.
\end{gather*}
Thus, $\xi(p_0)>0$ for $p_0\in(0,1)$, and therefore
$k^{**}>k^*$.
Hence, for $p_0>0$, the first branch of the bound lies strictly above
$T_{p_0}(k)$ for $0<k\leq k^*$.

We now compare \eqref{eq:p-flat} with the second branch of
\eqref{eq:ineq}.
Define
\begin{gather*}
\eta(k,p_0)
=
\left(\frac{2}{n+2}\right)^{\frac{2}{n}}
\frac{1}{k^2}
-
T_{p_0}(k).
\end{gather*}
For $p_0\in[0,1)$ and $0 < k < d / \tau$, 
the function $\eta(\cdot,p_0)$ is strictly convex. Indeed,
\begin{gather*}
\pdiff{\eta}{k^2}
=
6
\left(\frac{2}{n+2}\right)^{\frac{2}{n}}
\frac{1}{k^4}
+
(1-p_0)^{\frac{n+2}{2}}
\left(\frac{n}{n+2}\right)^{\frac{n}{2}}
n(n-1)k^{n-2}
>
0.
\end{gather*}
Thus, its critical point is the unique point of minimum.
Solving
\begin{gather*}
\pdif{\eta(k_*,p_0)}{k}
=
-2
\left(\frac{2}{n+2}\right)^{\frac{2}{n}}
\frac{1}{k_*^3}
+
(1-p_0)^{\frac{n+2}{2}}
\left(\frac{n}{n+2}\right)^{\frac{n}{2}}
n k_*^{n-1}
=
0,
\end{gather*}
we obtain
\begin{gather}
k_*
=
\left(\frac{n+2}{n}\right)^{\frac{1}{2}}
\left(\frac{2}{n+2}\right)^{\frac{1}{n}}
\frac{1}{\sqrt{1-p_0}}
=
\frac{k^*}{\sqrt{1-p_0}}.
\label{eq:k-star-env}
\end{gather}
Note that
\begin{gather*}
\frac{k_*}{d/\tau}
=
\left(\frac{2}{n+2}\right)^{1/n}<1.
\end{gather*}
Thus, the point $k_*$ lies within the interval
on which \eqref{eq:p-flat} is valid: $k_* < d / \tau$.

At this point,
\begin{gather*}
\left(\frac{2}{n+2}\right)^{\frac{2}{n}}
\frac{1}{k_*^2}
=
(1-p_0)\frac{n}{n+2},
\end{gather*}
and the stationarity condition gives
\begin{gather*}
(1-p_0)^{\frac{n+2}{2}}
\left(\frac{n}{n+2}\right)^{\frac{n}{2}}
k_*^n
=
\frac{2}{n}
\left(\frac{2}{n+2}\right)^{\frac{2}{n}}
\frac{1}{k_*^2}.
\end{gather*}
Therefore,
\begin{align*}
\eta(k_*,p_0)
&=
\left(1+\frac{2}{n}\right)
\left(\frac{2}{n+2}\right)^{\frac{2}{n}}
\frac{1}{k_*^2}
-
(1-p_0)
\\
&=
\left(1+\frac{2}{n}\right)
(1-p_0)\frac{n}{n+2}
-
(1-p_0)
=
0.
\end{align*}
Hence, the second branch of \eqref{eq:ineq} is tangent to
$T_{p_0}(k)$ at $k=k_*$.

Finally, for every prescribed $k'>k^*$, choose
\begin{gather*}
p_0
=
1-
\left(\frac{k^*}{k'}\right)^2
=
1-
\left(\frac{n+2}{n}\right)
\left(\frac{2}{n+2}\right)^{\frac{2}{n}}
\frac{1}{(k')^2}.
\end{gather*}
Since $k'>k^*$, this gives $p_0\in(0,1)$, and
\eqref{eq:k-star-env} yields $k_*=k'$.
Thus, the bound is attained at every $k'>k^*$ as well.

Combining this with the case $p_0=0$ for
$k'\in(0,k^*]$ proves the theorem.
\end{proof}

\begin{figure}
\centering
\includegraphics{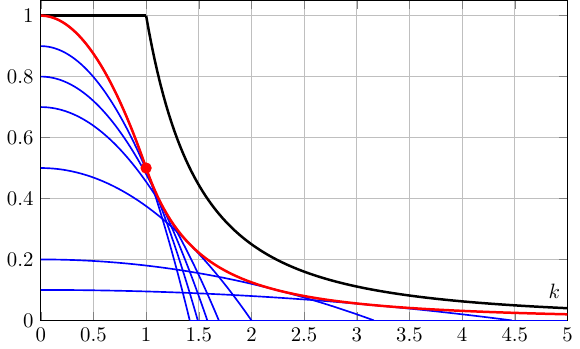}
\caption{The Gauss bound \eqref{eq:ineq} for $n=2$ (red~curve),
the corresponding Chebyshev bound (black curve),
and the tail functions $T_{p_0}(k)$ given by \eqref{eq:p-flat}
for $p_0 = 0, 0.1, 0.2, 0.3, 0.5, 0.8, 0.9$ (blue curves) 
as functions of the normalized radius $k = r / \tau$.
The right-hand limit at $k = 0$ of each blue curve is equal to $1-p_0$.
}
\label{fig:envelope}
\end{figure}

Figure~\ref{fig:envelope} shows the bound \eqref{eq:ineq} (red curve)
for the case $n=2$.
The horizontal axis represents the normalized radius $k = r / \tau$.
The solid point on the red curve marks the transition point \eqref{eq:k-transit}
between the two branches of the bound \eqref{eq:ineq}.
For $n=2$, the transition point is $k^*=1$.
The blue curves show the tail functions \eqref{eq:p-flat}
for different values of the parameter $p_0$;
the 
right-hand limit of each blue curve at $k = 0$
is equal to $1 - p_0$.
As established in Theorem~\ref{th:env},
the blue curve corresponding to $p_0=0$ coincides with the red curve
on the interval $0 \leq k \leq 1$.
The black curve represents the Chebyshev bound and is included for comparison.

\section{Conclusion}\label{seq:conc}

\begin{figure}
    \centering
    \includegraphics{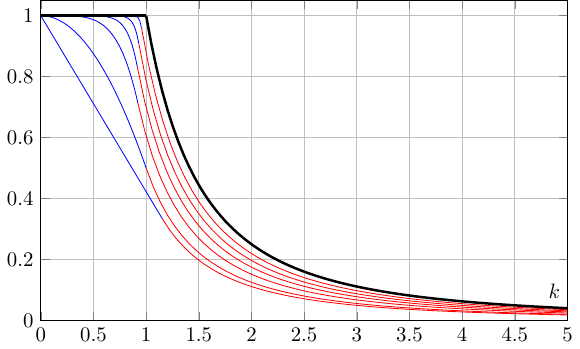}
    \caption{The Gauss bound \eqref{eq:ineq} for different dimensions
        $n = 1, 2, 5, 10, 20, 50$.
        The blue curves represent the first branch of the bound,
        the red curves represent the second branch,
        and the Chebyshev bound is shown in black.
        The horizontal axis represents the normalized radius $k = r / \tau$. 
        As the dimension increases, the Gauss bound approaches the Chebyshev bound.}
    \label{fig:ineq-mul-n}
\end{figure}

An explicit family of extremal star-unimodal distributions
of a simple form \eqref{eq:ext-dist} has been constructed
in this paper.
For all distributions in this family, the mode coincides
with the mean.
Thus, although inequality \eqref{eq:ineq} is established
without requiring this property,
the bound is attained within a narrower class of distributions.
It was under the assumption that the mean coincides with the mode
that the results of Stellato \cite{StellatoMaster}
were obtained.

It can also be observed that the same extremal property
is exhibited by distributions of the form
\begin{gather}
p_0 \delta_0
+
(1-p_0)\mathsf{P}_{U(B_d \cap K)},
\label{eq:ext-dist-K}
\end{gather}
where $K$ is a Borel cone with vertex at the origin
such that $\area[S_d]{S_d \cap K} > 0$.
Geometrically, the cone $K$ cuts out the same proportion
of the surface measure of each concentric sphere $S_r$,
$0<r\leq d$.
Consequently, the radial distribution function and the second
moment about the origin are exactly the same as those
of the distribution \eqref{eq:ext-dist}.
For distributions of the form \eqref{eq:ext-dist-K},
however, the mean and the mode do not coincide in general.

The construction of the extremal family was suggested
by the form of the majorant \eqref{eq:gtangent}.
When truncated at unity, the majorant has the same form
as the radial distribution function of the distributions
\eqref{eq:ext-dist} and \eqref{eq:ext-dist-K}.
The majorant itself appears to be of independent interest
in the theory of multivariate unimodal distributions.

The bound \eqref{eq:ineq} depends on the dimension $n$
of the space.
This dependence on $n$ has already been discussed
in \cite{StellatoMaster,GaussViaSemidef,Shang}.
As $n$ increases, the improvement of the Gauss bound
over the Chebyshev bound becomes smaller.
Nevertheless, for every finite $n$, the Gauss bound
is strictly tighter for all $k>0$.
In the limit as $n\to\infty$, the Gauss bound converges
pointwise to the Chebyshev bound.

Figure~\ref{fig:ineq-mul-n} shows the bound for
$n=1,2,5,10,20,50$.
As in Figure~\ref{fig:envelope}, the horizontal axis
represents the normalized radius $k=r/\tau$.
The first branch of \eqref{eq:ineq} is shown in blue,
the second branch in red,
and the Chebyshev bound in black.

A particularly interesting direction for further research
is the derivation of a multivariate analogue of the
Vysochanski\u{\i}--Petunin inequality
\cite{Pukelsheim,Vysochanskii}
for star-unimodal distributions,
providing a bound on the probability of large radial deviations
from the mean when the mean does not coincide with the mode.

\bibliographystyle{unsrt}
\bibliography{GaussIneq}

\end{document}